\documentclass[11pt,a4paper]{article}

\usepackage[T1]{fontenc}
\usepackage[utf8]{inputenc}
\usepackage{lmodern}
\usepackage{microtype}

\usepackage[margin=1.15in]{geometry}

\usepackage{amsmath}
\usepackage{amssymb}
\usepackage{amsthm}
\usepackage{mathtools}

\usepackage{mathrsfs}   
\usepackage{bm}         

\usepackage{tikz-cd}
\usepackage{graphicx}
\usepackage{booktabs}

\usepackage{enumitem}

\usepackage[
colorlinks=true,
linkcolor=blue,
citecolor=blue,
urlcolor=blue
]{hyperref}

\usepackage[nameinlink,noabbrev]{cleveref}

\usepackage{aliascnt}

\theoremstyle{plain}

\newaliascnt{cor}{thm}

\aliascntresetthe{cor}

\newaliascnt{lemma}{theorem}
\newtheorem{lemma}[lemma]{Lemma}
\aliascntresetthe{lemma}

\newaliascnt{proposition}{theorem}
\newtheorem{proposition}[proposition]{Proposition}
\aliascntresetthe{proposition}

\newaliascnt{corollary}{theorem}

\aliascntresetthe{corollary}

\newtheorem*{theorem*}{Theorem}
\newtheorem*{proposition*}{Proposition}

\newtheorem{theoremA}{Theorem}

\newaliascnt{propositionA}{theoremA}

\aliascntresetthe{propositionA}

\newaliascnt{corollaryA}{theoremA}
\newtheorem{corollaryA}[corollaryA]{Corollary}
\aliascntresetthe{corollaryA}

\theoremstyle{definition}

\newaliascnt{definition}{theorem}
\newtheorem{definition}[definition]{Definition}
\aliascntresetthe{definition}

\newaliascnt{remark}{theorem}
\newtheorem{remark}[remark]{Remark}
\aliascntresetthe{remark}

\newaliascnt{remarks}{theorem}

\aliascntresetthe{remarks}

\newaliascnt{example}{theorem}
\newtheorem{example}[example]{Example}
\aliascntresetthe{example}

\numberwithin{equation}{section}

\crefname{theorem}{theorem}{theorems}
\Crefname{theorem}{Theorem}{Theorems}

\crefname{lemma}{lemma}{lemmas}
\Crefname{lemma}{Lemma}{Lemmas}

\crefname{proposition}{proposition}{propositions}
\Crefname{proposition}{Proposition}{Propositions}

\crefname{corollary}{corollary}{corollaries}
\Crefname{corollary}{Corollary}{Corollaries}

\crefname{definition}{definition}{definitions}
\Crefname{definition}{Definition}{Definitions}

\crefname{remark}{remark}{remarks}
\Crefname{remark}{Remark}{Remarks}

\crefname{remarks}{remarks}{remarks}
\Crefname{remarks}{Remarks}{Remarks}

\crefname{example}{example}{examples}
\Crefname{example}{Example}{Examples}

\crefname{thm}{theorem}{theorems}
\Crefname{thm}{Theorem}{Theorems}

\crefname{cor}{corollary}{corollaries}
\Crefname{cor}{Corollary}{Corollaries}

\crefname{theoremA}{theorem}{theorems}
\Crefname{theoremA}{Theorem}{Theorems}

\crefname{propositionA}{proposition}{propositions}
\Crefname{propositionA}{Proposition}{Propositions}

\crefname{corollaryA}{corollary}{corollaries}
\Crefname{corollaryA}{Corollary}{Corollaries}

\renewcommand{\P}{\mathbb{P}}

\DeclareMathOperator{\Spec}{Spec}

\DeclareMathOperator{\Bir}{Bir}

\DeclareMathOperator{\PGL}{PGL}

\newcommand{\cO}{\mathcal{O}}

\title{The Blanc-Furter topological obstruction for the groups of birational transformations of ruled varieties}

\author{
	Pascal Fong
	\thanks{Institut für Algebraische Geometrie, Leibniz Universität Hannover.
		Email: \texttt{fong@math.uni-hannover.de}}
	\and
	Christian Urech
	\thanks{Department of Mathematics, ETH Zurich.
		Email: \texttt{christian.urech@math.ethz.ch}}
}

\date{\today}

\begin{document}
	
	\maketitle
	
	\begin{abstract}
		Using a topological obstruction, Blanc-Furter proved that over an algebraically closed field and for $n\geq 2$, the Cremona groups $\Bir(\P^n)$ are not homeomorphic to ind-algebraic varieties. We extend their results to the groups of birational transformations of ruled varieties.  
	\end{abstract}
	
	
	\section{Introduction}
	
	To an irreducible algebraic variety $X$ (i.e., an irreducible reduced, separated scheme of finite type) over a field $k$ we associate its group of birational transformations $\Bir(X)$. In \cite{Demazure}, Demazure introduced the notion of algebraic families of birational transformations and defined a topological structure on $\Bir(X)$ (see \Cref{def:Demazure_Serre}). An approach that was taken up again by Serre (\cite{Serre}). It was a long-standing open question, whether one can equip $\Bir(X)$ with some universal structure, namely, whether $\Bir(X)$ can be given the structure of an ind-algebraic group. In \cite{Hanamura}, Hanamura showed that $\Bir(X)$ can be equipped with a scheme structure, if one only considers flat families of birational transformations, the general case remains open however. Blanc and Furter proved that over an algebraically closed field and for $n\geq 2$, the space $\Bir(\mathbb P^n)$, equipped with the Demazure–Serre topology, is not homeomorphic to an ind-algebraic variety endowed with either the ind-topology or the Zariski topology (see \Cref{def:ind_algebraic}). Their proof uses that $\Bir(\P^n)$ admits a closed irreducible subset having an attractive point.
	
	\medskip
	
	In this article, we extend the results of Blanc and Furter to ruled varieties. We do this by constructing a closed irreducible subset of $\Bir(X\times\mathbb P^1)$ with an attractive point, where $X$ is an irreducible variety of positive dimension over an algebraically closed field. The new input is the construction, due to Regeta, Urech, and van Santen, of closed parameter maps $H_d\to\Bir(Z)$ for any projective variety $Z$ (see \Cref{def:RUVS} and \Cref{prop:H_d}). Using their results, we prove the following:
	
	\begin{theoremA}\label{thm:A}
		Assume that $k$ is algebraically closed and let $X$ be an irreducible smooth projective variety of positive dimension over $k$. Then the group of birational transformations $\Bir(X\times \P^1)$, endowed with the Demazure-Serre topology, is infinite dimensional, but not homeomorphic to an ind-algebraic variety endowed with either the ind-topology or the Zariski topology.
	\end{theoremA}
	
	The obstruction of ind-algebraicity is purely topological as for the Cremona groups in \cite{BF}. Over an arbitrary field $k$,  \Cref{thm:A} implies that the functor $\Bir_{X\times \P^1}$ is not representable by an ind-algebraic variety:
	
	\begin{corollaryA}\label{coro:B}
		Let $X$ be a smooth projective geometrically integral variety of positive dimension over a field $k$. Then the functor $\Bir_{X\times \P^1}$ is not representable by an ind-algebraic variety.
	\end{corollaryA}

	In dimension two, this answers the question when the group of birational transformations is homeomorphic to an ind-algebraic variety. Indeed, combining \cite{BF} with \Cref{thm:A}, we derive the following consequence:
	
	\begin{corollaryA}\label{coro:C}
		Let $S$ be an irreducible surface over an algebraically closed field $k$ of characteristic 0. Then $\Bir(S)$ is homeomorphic to an ind-algebraic variety if and only if $\Bir(S)$ is finite dimensional.
	\end{corollaryA}

	This settles the following question  in dimension 2:
	
	\medskip 
	\textbf{Question:}
	Is there a variety $X$ such that $\Bir(X)$ is homeomorphic to an ind-algebraic variety of infinite dimension?
	
    \medskip
	
	However, the question remains open in general. It follows from \Cref{thm:A} and \Cref{coro:C} 
	that if such a variety exists, then necessarily $X$ is not ruled and has $\dim(X)\geq 3$. Moreover, over an algebraically closed field of characteristic zero $X$ must be uniruled, as we will deduce from a theorem by Hanamura in Proposition~\ref{prop:uniruled}.
	
	\section{Preliminaries}

	\subsection{The involved topologies}
	
	We recall the notion of families of birational maps due to Demazure and Serre, which equips $\Bir(X)$ with the \emph{Demazure-Serre topology} (see \cite{Demazure,Serre}):
	
	\begin{definition}\label{def:Demazure_Serre}
		Let $X$ be a variety over $k$.
		\begin{enumerate}
			\item The \emph{functor of birational transformations} of $X$ is the group functor
			\[
			\Bir_X\colon \mathrm{(Sch/k)}^{op} \to \mathrm{Groups},
			\]
			which associates to a scheme $T$ over $k$ the group of $T$-birational maps 
			\[
			f\colon T\times X \dashrightarrow T\times X
			\]
			inducing an isomorphism $U \to V$, where $U$ and $V$ are universally schematically dense open subsets of $T\times X$ whose projections onto $T$ are surjective. 
			
			\item For each $k$-point $t\in T$, an element $f\in \Bir_X(T)$ induces a birational map 
			\[
			\begin{array}{cccc}
				f_t\colon & X & \dashrightarrow & X \\
				& x& \longmapsto & \pi_2(f(t,x)),
			\end{array}
			\]
			where $\pi_2$ denotes the second projection. The map 
			\[
			\begin{array}{ccc}
				T(k) & \longrightarrow & \Bir(X) \\
				t & \longmapsto & f_t
			\end{array}
			\]
			is called a \emph{morphism} from $T$ to $\Bir(X)$, or a \emph{family of birational transformations}. 
			\item A subset $F\subset \Bir(X)$ is \emph{closed} if for every irreducible variety $T$ and every morphism $T\to \Bir(X)$,
			the preimage of $F$ is closed in $T$.
            \item The \emph{dimension} of $\Bir(X)$ is the
supremum over all $n$ such that there exists an injective morphism $T\to\Bir(X)$ from a variety $T$ of dimension $n$.
		\end{enumerate}
	\end{definition}

	The goal of this paper is to determine whether the group $\Bir(X)$ could be equipped with a structure of an ind-algebraic variety. Below we recall the definition and the two classical topologies that can be defined on an ind-algebraic variety:
	
	\begin{definition}\label{def:ind_algebraic}
		Let 
		\[
		X_1 \hookrightarrow X_2 \hookrightarrow X_3 \hookrightarrow \ldots
		\]
		be a sequence of closed embeddings of algebraic varieties. The inductive limit
		\[
		X =  \varinjlim_{i} X_i
		\]
		is called an \emph{ind-algebraic variety}. Two topologies can be put on $X$:
		\begin{enumerate}
			\item The \emph{ind-topology}, where a subset $F\subset X$ is closed if $F\cap X_i \subset X_i$ is closed for every $i$.
			\item The \emph{Zariski topology}, where for every affine ind-subvariety 
			\[
			Y = \varinjlim_{i} Y_i \subset X
			\]
			with each $Y_i \subset X_i$ being affine, the closed subsets $F\subset Y$ are defined as the zero sets of regular functions in
			\[
			k[Y] = \varprojlim_i k[Y_i ].
			\]
		\end{enumerate}
	\end{definition}
	
	\begin{remark} 
		The ind-topology and the Zariski topology on ind-algebraic varieties have been introduced by Shafarevich and Kambayashi, respectively (see \cite{ShafarevichI,ShafarevichII,KambayashiI,KambayashiII}). In \cite{Stampfli}, these two topologies are compared; in particular, we have that:
		\begin{enumerate}
			\item The ind-topology and the Zariski topology coincide if $X$ is an algebraic variety.
			
			\item The Zariski topology is coarser than the ind-topology. Indeed, assume that $Y\subset X$ is affine and $F=V(S)\subset Y$ is closed for the Zariski topology. Then for every $f\in S\subset k[Y]$, we denote the restriction $f_i\in k[Y_i]$ on $Y_i$, and we have
			\[
			F \cap Y_i = V(\{f_i,f\in S\}).
			\]
			Hence, $F$ is closed for the ind-topology.
		\end{enumerate}
	\end{remark}

\subsection{Hanamura's scheme structure of \texorpdfstring{$\Bir(X)$}{Bir(X)}}

Considering only flat families of birational transformations, Hanamura showed in \cite{Hanamura} that $\Bir^{\mathrm{flat}}(X)$ is an open subset of the Hilbert scheme of $X\times X$. In \cite{Hanamura_non-uniruled}, he showed that for non-uniruled varieties, there exists a suitable projective birational model $Y$ such that $\Bir^{\mathrm{flat}}(Y)_{red}$ has a structure of a group scheme locally of finite type. We use Hanamura’s dimension bound for flat families to describe the Demazure–Serre topology of $\Bir(X)$ when $X$ is non-uniruled.

    \begin{proposition}\label{prop:uniruled}
    Assume that $k$ is algebraically closed of characteristic zero. Let $X$ be an irreducible non-uniruled variety of positive dimension over $k$. Then the group of birational transformations $\Bir(X)$ is finite dimensional and homeomorphic to a disjoint union of at most countably
    many copies of the variety underlying a connected algebraic group. In particular, it is homeomorphc to an  ind-algebraic variety.
\end{proposition}
	
\begin{proof}
    We may assume that $X$ is projective.
    Let $\varphi\colon T\to \Bir(X)$ be an injective family of birational transformations. Then there exists, by \cite[Lemma~3.7]{RUVS}, an open dense subset $U\subset T$ on which the graphs of the family define a morphism from $U$ to
    Hanamura's scheme of birational graphs in $\operatorname{Hilb}(X\times X)$. By \cite[Theorem 2.1]{Hanamura_non-uniruled}, there is a bound on the dimension  of $U$. Hence, also the dimension of $T$ is bounded.

    Let now $\Bir(X)^\circ$ be the connected component of the identity with respect to the Demazure-Serre topology. By \cite[Corollary~4.11]{RUVS}, $\Bir(X)^\circ$ is closed, open, and has at most countable index in $\Bir(X)$. By \cite[Proposition~6.1]{RUVS}, $\Bir(X)^\circ$  is an algebraic subgroup. This proves the claim.
\end{proof}
	
	\subsection{The Blanc-Furter topological obstruction}
	
	In this section, we assume that $k$ is algebraically closed. Let us recall the notion of attractive points used by Blanc-Furter, see \cite[\S 4]{BF}. 
	
	\begin{definition}\label{def:attractive_point} ({\cite[Definition 4.1]{BF}})
		Let $X$ be a topological space. A closed point $p\in X$ is an \emph{attractive point} if $X$ contains an infinite proper closed subset and if $p$ is contained in every infinite closed subset of $X$. 
	\end{definition}
	
	The following key result of Blanc-Furter serves as a topological obstruction to $\Bir(\P^n)$ being an ind-algebraic variety.
	
	\begin{lemma}[{\cite[Lemma 4.2]{BF}}]\label{lem:no_attractive_point}
		Let $X$ be an ind-algebraic variety, equipped with the Zariski topology or the ind-topology. Then the set of attractive points of any closed irreducible subset of $X$ is empty.
	\end{lemma}
	
	To show that the Cremona group has no structure of ind-algebraic variety, Blanc-Furter construct explicitly attractive points in a closed irreducible subset $V\subset \Bir(\P^n)$, as recalled below: 
	
	\begin{example}\label{ex:BF}
		Let $d,n\geq 2$. Let $W_d$ be the set of equivalence classes of non-zero $(n+1)$-tuples $h=(h_0,\ldots , h_n)$ of homogeneous polynomials of degree $d$, where the equivalence relation is defined as
		\[
		(h_0, \ldots , h_n) \sim (\lambda h_0,\ldots,\lambda h_n)
		\]
		for every $\lambda\in k^*$. Let $H_d\subset W_d$ be the subset of elements $h=(h_0,\ldots , h_n)$ such that the induced rational map
		\[
		\begin{array}{cccc}
			\psi_h \colon & \P^n & \dashrightarrow & \P^n \\
			& [x_0: \ldots : x_n] & \longmapsto & [h_0(x_0, \ldots , x_n) : \ldots : h_n(x_0, \ldots , x_n)]
		\end{array}
		\]
		is birational (see \cite[Definition 2.3]{BF}). By \cite[Lemma 2.4]{BF}, the map $\pi_d\colon H_d\to \Bir(\P^n),h\mapsto \psi_h$, is a morphism in the sense of \Cref{def:Demazure_Serre}.
		
		Let $\widehat{V}=\P^2\setminus \{[0:0:1],[0:1:0]\}$ and let $\widetilde{\rho}\colon \widehat{V} \to H_2$ be the morphism
		\[
		[a:b:c] \mapsto [x_0(ax_2 +cx_0): x_1(ax_2 +bx_0):x_2(ax_2 +cx_0):\ldots: x_n(ax_2 +cx_0)],
		\]
		and set $V = \pi_2\circ \widetilde{\rho}(\widehat{V})$ (see \cite[Example 3.1]{BF}). A key result of Blanc-Furter is the following: $V\subset \Bir(\P^n)$ is a closed subset and the map $\widehat{V} \to V$ is a topological quotient (see \cite[Lemma 3.3]{BF}). These properties allow them to show that the identity is an attractive point of $V$ (see \cite[Proposition 4.4]{BF}).
	\end{example}
	
	In view of using \Cref{lem:no_attractive_point} for a ruled variety $X$, we would like to construct an irreducible closed subset $V\subset \Bir(X)$ with an attractive point. Following \Cref{ex:BF}, we make use of a parameter space $\pi_d\colon H_d\to \Bir(X)$ generalized by Regeta-Urech-van Santen.
	
	\begin{definition}(\cite[Definition 4.1]{RUVS}) \label{def:RUVS}
		Let $X$ be an irreducible variety with a fixed non-degenerate closed embedding $X\subset \P^n$ and let $I(X)\subset k[x_0,\ldots,x_n]$ be the ideal generated by homogeneous polynomials vanishing on $X$. We also denote by $k[x_0,\ldots,x_n]_d$ the vector space of homogeneous polynomials of degree $d$ and we define
		\[
		I(X)_d:=I(X)\cap k[x_0,\ldots,x_n]_d.
		\]
		For every integer $d\geq 1$, we define:
		\begin{enumerate}
			\item $P_d:=\P((k[x_0,\ldots,x_n]_d/I(X)_d)^{n+1})$.
			\item The closed subvariety $W_d\subset P_d$ consisting of elements $f=(f_0,\ldots,f_n)\in P_d$ such that for every homogeneous polynomial $r \in I(X)$, we have
			\[
			r(f_0,\ldots,f_n) =0 
			\]
			in $k[x_0,\ldots,x_n]/I(X)$. In this case, $f$ induces a rational map 
			\[
			\begin{array}{cccc}
				\psi_f  \colon & X & \dashrightarrow & X \\
				&[x_0:\ldots:x_n] & \longmapsto & [f_0(x_0,\ldots,x_n):\ldots :f_n(x_0,\ldots,x_n)].
			\end{array}
			\]
			\item The subset $H_d\subset W_d$ consisting of elements $f$ such that $\psi_f$ is birational. We denote by $\pi_d\colon H_d \to \Bir(X)$ the induced map $f\mapsto \psi_f$.
		\end{enumerate}
	\end{definition}
	
	We will use the following result from Regeta-Urech-van Santen.
	
	\begin{proposition}[{\cite[Lemma 4.2, Corollary 4.4]{RUVS}}] \label{prop:H_d}
		The following hold:
		\begin{enumerate}
			\item $H_d\subset W_d$ is locally closed.
			\item The map $\pi_d\colon H_d \to \Bir(X)$ is a morphism in the sense of \Cref{def:Demazure_Serre}.
			\item The morphism $\pi_d\colon H_d \to \Bir(X)$ is closed.
		\end{enumerate}
	\end{proposition}
	
	
	We now construct the following example, which was inspired by \cite[Example 3.1]{BF}.
	
	\begin{example}\label{ex:key}
		Let $X$ be a smooth projective variety of positive dimension and let $u\in k(X)$ be a non-constant rational function. We define the map
		\[
		\begin{array}{cccc}
			\varphi \colon & \P^2 & \longrightarrow &  \P(\mathrm{Mat}_2(k(X))) \\
			& [a:b:c] & \longmapsto & 
			\begin{pmatrix} au-b & 0 \\ 0 & au-c \end{pmatrix}.
		\end{array}
		\]
		Let $\widehat{V} = \P^2 \setminus \{[0:0:1],[0:1:0]\}$. Let us notice that $\varphi(q) \in \PGL_2(k(X))$ if and only if $q\in \widehat{V}$.
		Denote by $V$ the image of $\widehat{V}$ by $\varphi$. Then $\varphi$ maps the line $L=\{b=c\}$ to the identity and since $u$ is non-constant, $\varphi$ induces a bijection $\widehat{V} \setminus L \to V \setminus \{\mathrm{id}\}$. 
	\end{example}
	
	To work with the parameter space $\pi_d\colon H_d \to \Bir(X\times \P^1)$ from \Cref{def:RUVS}, we now choose the following non-degenerate closed embedding $X\times \P^1 \hookrightarrow \P^n$. 
	
	\medskip
	
	\textbf{Setup.} Let $u\in k(X)$ be a non-constant rational function, as in \Cref{ex:key}, and $D$ be the pole divisor of $u$. Notice that for each $q=[a:b:c]\in \P^2$, the rational functions $f_q=au-b$ and $g_q=au-c $ are global sections of $\cO_X(D)$. 
	
	Let $A$ be a very ample divisor on $X$ such that $B=A+D$ is also very ample. Fix a basis $e_0,\ldots ,e_m$ of $H^0(X,\cO_X(B))$. Then the Segre embedding associated to the very ample line bundle $\cO_X(B) \boxtimes \cO_{\P^1}(1)$ is given by
	\[
	\begin{array}{cccc}
		\Sigma \colon & X\times \P^1 & \hookrightarrow & 
		\P^n \\
		& (x,[z_0:z_1]) & \mapsto & [e_0(x)z_0:\ldots : e_m(x)z_0:e_0(x)z_1:\ldots : e_m(x)z_1]
	\end{array}
	\]
	where $n=2m+1$. We denote the coordinates in $\P^n$ as $z_{ij} = e_i(x)z_j$, with $i=0,\ldots,m$ and $j=0,1$.
	
	\begin{lemma}\label{lem:H_2}
		Notations as in \Cref{ex:key}. With respect to the above Segre embedding $\Sigma$, the following hold:
		\begin{enumerate}
			\item There exists a closed immersion $j\colon \P^2 \hookrightarrow W_2$ such that for every $q\in \P^2$, $j(q)$ induces a rational map $\P^n\dashrightarrow \P^n$ whose restriction to $X\times \P^1$ equals $\varphi(q)$.
			\item The restriction of $j$ yields a closed immersion $\widehat{j}\colon \widehat{V} \hookrightarrow H_2$, such that the following diagram commutes
			\[
			\begin{tikzcd}
				\widehat{V} \ar[rr,"\varphi_{\vert \widehat{V}}"] \ar[rd,"\widehat{j}" '] & & \Bir(X\times \P^1) \\
				& H_2 \ar[ru, "\pi_2"'] &.
			\end{tikzcd}
			\]
			Moreover, the image $V\subset \Bir(X\times \P^1)$ is contained in the subgroup $\PGL_2(k(X))$.
		\end{enumerate}
	\end{lemma}
	
	\begin{proof}
		\begin{enumerate}
			\item Fix $\alpha \in H^0(X,\cO_X(A))$ and $\beta \in H^0(\P^1,\cO_{\P^1}(1))$, both nonzero global sections. For every $q=(a,b,c)\in k^3$, we have that $f_q=au-b$ and $g_q=au-c$ are global sections of $\cO_X(D)$. Hence, $F_q=\alpha f_q \boxtimes \beta$ and $G_q=\alpha g_q \boxtimes \beta$ are global sections of $\cO_X(B) \boxtimes \cO_{\P^1}(1)$.
			Since $\Sigma^*\cO_{\P^n}(1) = \cO_X(B) \boxtimes \cO_{\P^1}(1)$, it implies that $F_q$ and $G_q$ are hyperplane sections with respect to the Segre embedding $\Sigma\colon X\times \P^1 \hookrightarrow \P^n$.
			
			Then we define $i\colon k^3 \to (k[ z_{00}, \ldots , z_{m0} ,  z_{01}, \ldots ,  z_{m1}]_2/I(X\times \P^1)_2)^{2m+2}$ as
			\[
			q=(a,b,c) \mapsto  (F_q  z_{00}, \ldots , F_q z_{m0} ,  G_q  z_{01}, \ldots ,  G_q  z_{m1}),
			\]
			which is a linear map.
			Let $j\colon \P^2 \to P_2$ be the morphism of projective spaces induced by $i$, which is given by
			\[
			[q] \mapsto [F_q  z_{00}: \ldots : F_q z_{m0} :  G_q  z_{01}: \ldots :  G_q  z_{m1}].
			\]
			The above element $j(q)$ yields a rational map $\P^n \dashrightarrow \P^n$ whose restriction to $X\times \P^1$ (via the embedding $\Sigma$) yields a $X$-rational self-map of $X\times \P^1$ given by
			\[
			(x,[z_0:z_1]) \mapsto (x,[f_q(x)z_0:g_q(x)z_1]).
			\]
			In particular, $j(q) \in W_2$ equals $\varphi(q)$ as rational self-maps of $X\times \P^1$.
			It remains to see that $j$ is a closed immersion. Injectivity follows from the fact that $\alpha, \beta,u$ are fixed, and it is closed because $j=\P(i)$ comes from a linear map.
			
			\item This follows from the fact that $q\in \widehat{V}$ if and only if $\varphi(q) \in \PGL_2(k(X))$. In this case, $j(q)$ induces a $X$-birational self-map of $X\times \P^1$, and hence an element of $H_2$, and this gives the stated commutative diagram.
		\end{enumerate}
	\end{proof}
	
	\begin{lemma}\label{lem:topo_quotient}
		With the notations as in \Cref{ex:key}, the following hold:
		\begin{enumerate}
			\item The subset $V\subset \Bir(X\times \P^1)$ is closed and contained in $\PGL_2(k(X))$.
			\item The map $\varphi_{\vert \widehat{V}}\colon \widehat{V} \to V$ is a topological quotient.
		\end{enumerate}
	\end{lemma}
	
	\begin{proof}
		\begin{enumerate}
			\item By \Cref{lem:H_2}, $\widehat{j}$ is a closed immersion. The morphism $\pi_2$ is also closed by \Cref{prop:H_d}. Thus, $\varphi_{\vert \widehat{V}}$ is also closed, and it follows that $V\subset \Bir(X\times \P^1)$ is a closed subset.
			\item The map $\varphi_{\vert \widehat{V}}$ is a continuous closed surjection; hence, it is a topological quotient.
		\end{enumerate}
	\end{proof}
	
	\section{Proofs of the main results}
	
	We are now ready to prove the main theorem of this article. 
	
	\begin{proof}[Proof of \Cref{thm:A}]
        Let us first note that $\Bir(X\times\mathbb{P}^1)$ is infinite dimensional. Indeed, we can construct injective families of birational transformations of abritrary high dimension by considering transformations  of the form $(x,y)\mapsto (x, y+f(x))$ for $f\in k(C)$.
        
		To see that $\Bir(X\times\mathbb{P}^1)$ is not homeomorphic to an ind-algebraic variety, we use \Cref{ex:key}. The subset $\widehat{V} \subset \P^2$ is irreducible and every infinite closed subset of $\P^2$ meets the line $L = \{b=c\}$. By \Cref{lem:topo_quotient}, the map $\varphi_{\vert \widehat{V}} \colon \widehat{V} \to V$ is a topological quotient and it maps $L$ to the identity. Therefore, $V$ is irreducible and every infinite closed subset of $V$ contains the identity element, meaning that it is an attractive point of $V$. Thus, $\Bir(X\times \P^1)$ is not homeomorphic to an ind-algebraic variety by \Cref{lem:no_attractive_point}.
	\end{proof}	
	
	\begin{proof}[Proof of \Cref{coro:B}]
		Let $K$ be an algebraic closure of $k$ and let $Z=X\times \P^1$. Assume by contradiction that the group functor $\Bir_{Z}$ is represented by an ind-algebraic variety $G$ over $k$. Then the base change $\Bir_{Z_K}=\Bir_Z \times_{\Spec(k)} \Spec(K)$ is as well represented by an ind-algebraic variety, namely $G_{K}$. This contradicts \Cref{thm:A}.
	\end{proof}

	\begin{proof}[Proof of \Cref{coro:C}]
		We can assume that $S$ is smooth and projective.
		
		If $\kappa(S)\geq 0$, then $S$ is not uniruled and we obtain from Proposition~\ref{prop:uniruled} that $\Bir(S)$ is a finite dimensional group scheme. 
		
		If $\kappa(S)<0$, then $S$ is birational to $C\times \P^1$, where $C$ is a smooth projective curve. We note that in this case, $\Bir(S)$ is infinite dimensional by considering birational transformations of $C\times \mathbb{P}^1$ of the form $(x,y)\mapsto (x, y+f(x))$ for $f\in k(C)$. The result follows from \Cref{thm:A}.
	\end{proof}

	\section*{Acknowledgements}
	
	The authors are thankful to Ludvig Modin and Quentin Posva for useful discussions on the topic of this article.
	
	\section*{AI Disclosure} The authors used AI models for language editing and an LLM checked a preliminary version of this preprint. No AI was used to generate the mathematical ideas in this article. 
	
	
	\bibliographystyle{alpha} 
	\bibliography{biblio} 	
	
\end{document}